\documentclass[11pt,letterpaper]{amsart}
\usepackage[T1]{fontenc}
\usepackage{lmodern,mathtools,amssymb,amsthm,microtype}
\usepackage[letterpaper,margin=1in]{geometry}
\usepackage{tikz}
\usepackage[colorlinks=true,linkcolor=blue,citecolor=blue,urlcolor=blue,
  pdfauthor={Caden Young},bookmarksnumbered,
  pdftitle={The sharp gradient bound for the planar torsion function}]{hyperref}

\newtheorem{theorem}{Theorem}[section]
\newtheorem{proposition}[theorem]{Proposition}
\newtheorem{lemma}[theorem]{Lemma}

\numberwithin{equation}{section}
\newcommand{\R}{\mathbb R}
\newcommand{\C}{\mathbb C}
\newcommand{\HH}{\mathbb H}
\newcommand{\E}{\mathcal E}
\newcommand{\Q}{\mathcal Q}
\newcommand{\rd}{\mathrm{d}}
\newcommand{\norm}[1]{\lVert#1\rVert}
\newcommand{\pv}{\operatorname{pv}}
\allowdisplaybreaks[1]
\title[The optimal planar torsion gradient]{The sharp gradient bound for the planar torsion function}
\author{Caden Young}
\address{University of Tulsa, Tulsa, Oklahoma, USA}
\date{December 2026}

\begin{document}
\begin{abstract}
Let $u_D$ solve $-\Delta u_D=1$ in a bounded convex planar domain $D$
with zero boundary values. We determine the best constant in
$\|\nabla u_D\|_\infty\le C_*\sqrt{|D|}$ and show that the maximizing
domain is unique up to similarity. Both $C_*$ and the domain are given
by the second eigenfunction of the restricted half-Laplacian on $(-1,1)$.
\end{abstract}
\maketitle

\section{Introduction}
Let $D$ be a bounded convex domain in $\R^2$ and let $u_D\in H^1_0(D)$
solve
\[
 -\Delta u_D=1\quad\text{in }D,\qquad u_D=0\quad\text{on }\partial D.
\]
We are interested in the largest possible value of
$G(D)=\norm{\nabla u_D}_{L^\infty(D)}$ when $|D|=1$.
Since $u_{sD}(sx)=s^2u_D(x)$, this amounts to finding the best
constant in the inequality
\begin{equation}\label{sharp}
 J(D):=\frac{G(D)}{\sqrt{|D|}}\le C.
\end{equation}
Beck et al.\ \cite[proof of Theorem~3]{Beck} proved \eqref{sharp} with
$C=1/\sqrt{2\pi}$. Hoskins and Steinerberger
\cite[Theorem~1 and Figure~1]{HS} showed that the optimal constant
is strictly smaller and found a numerical example with
$J(D)\approx0.358126008$.

The boundary of their domain appears nearly flat where the gradient
is largest. Hoskins and Steinerberger asked whether the boundary of a
maximizer is smooth and whether its curvature vanishes at just one
point. Burdzy, Ftouhi and Mariano \cite[Theorem~1.1]{BFM} subsequently
proved that a maximizer exists and that every maximizer has $C^1$
boundary containing a line segment.

We show that the maximizer is unique up to similarity. A single
eigenfunction on an interval gives both a parametrization of its
boundary and a formula for the sharp constant.

Let $a$ be the second eigenvalue of the restricted half-Laplacian on
$I=(-1,1)$. Here we extend functions by zero outside $I$ and use the
Fourier multiplier $|\xi|$ on $\R$. A real eigenfunction $\phi$ for $a$
is odd, and we choose its sign so that $\phi>0$ on $(0,1)$. Put
\begin{equation}\label{moments}
 Y(t)=\int_t^1\phi(s)\,\rd s,\qquad
 M=\int_I Y(t)\,\rd t,\qquad N=\int_I Y(t)^2\,\rd t.
\end{equation}
Identify $\R^2$ with $\C$, write $\HH$ for the upper half-plane and set
\begin{equation}\label{map}
 F(z)=-\frac1\pi\int_I\frac{Y(t)}{z-t}\,\rd t,\qquad
 \Omega=F(\HH),\qquad C_*=\left(\frac{N}{2aM^2}\right)^{1/2}.
\end{equation}

\begin{theorem}\label{main}
The best constant in \eqref{sharp} is $C_*$. Equality holds if and
only if $D$ is similar to $\Omega$.

The map $F$ is conformal and one-to-one on $\HH$, and $\Omega$ is a
bounded convex domain of area $aN/2$. The boundary values of $F$ on
$I$ parametrize a real analytic arc of positive curvature. The rest
of $\partial\Omega$ is a line segment whose midpoint is the unique
point of $\overline\Omega$ at which $|\nabla u_\Omega|$ is maximal.
\end{theorem}

Multiplying $\phi$ by $s>0$ dilates $\Omega$ by $s$. Thus $C_*$ and
the area-one maximizer $\Omega_*=|\Omega|^{-1/2}\Omega$ are independent
of the normalization of $\phi$.

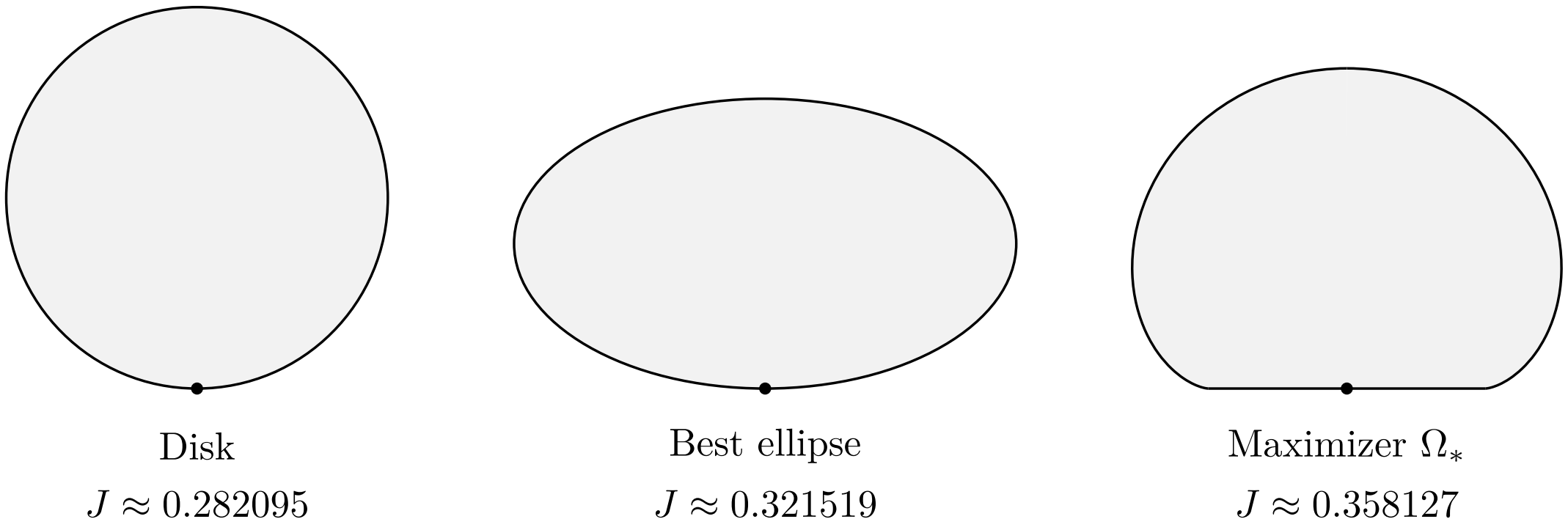
\begin{figure}[t]
\centering
\begin{tikzpicture}[x=3.05cm,y=3.05cm,line width=.65pt,font=\small]
 \draw[fill=black!5] (0,.564190) circle[radius=.564190];
 \fill (0,0) circle[radius=1.55pt];
 \node at (0,-.17) {Disk};
 \node at (0,-.34) {$J\approx0.282095$};
 \begin{scope}[shift={(1.68,0)}]
 \draw[fill=black!5] (0,0.428691) ellipse[x radius=0.742515,y radius=0.428691];
 \fill (0,0) circle[radius=1.55pt];
 \node at (0,-.17) {Best ellipse};
 \node at (0,-.34) {$J\approx0.321519$};
 \end{scope}
 \begin{scope}[shift={(3.40,0)}]
 % Cubic Hermite interpolation of the right half of the Cauchy trace.
 \def\halfarc{(0.409599,0.000000)
  .. controls (0.409599,-0.000000) and (0.411187,-0.000002) .. (0.414348,0.000435)
  .. controls (0.417508,0.000872) and (0.422245,0.001748) .. (0.428481,0.003547)
  .. controls (0.434717,0.005346) and (0.442456,0.008069) .. (0.451507,0.012247)
  .. controls (0.460559,0.016425) and (0.470926,0.022059) .. (0.482256,0.029696)
  .. controls (0.493586,0.037333) and (0.505882,0.046978) .. (0.518588,0.059134)
  .. controls (0.531294,0.071290) and (0.544411,0.085965) .. (0.557162,0.103538)
  .. controls (0.569912,0.121111) and (0.582295,0.141590) .. (0.593333,0.165128)
  .. controls (0.604370,0.188667) and (0.614056,0.215271) .. (0.621283,0.244763)
  .. controls (0.628509,0.274256) and (0.633266,0.306642) .. (0.634436,0.341333)
  .. controls (0.635606,0.376024) and (0.633178,0.413020) .. (0.626195,0.451296)
  .. controls (0.619211,0.489572) and (0.607660,0.529122) .. (0.590932,0.568532)
  .. controls (0.574203,0.607943) and (0.552289,0.647201) .. (0.525094,0.684646)
  .. controls (0.497899,0.722090) and (0.465421,0.757704) .. (0.428182,0.789789)
  .. controls (0.390944,0.821875) and (0.348950,0.850416) .. (0.303344,0.873937)
  .. controls (0.257737,0.897458) and (0.208530,0.915945) .. (0.157369,0.928394)
  .. controls (0.106207,0.940843) and (0.053109,0.947246) .. (0.000000,0.947246)}
 \foreach \sign in {1,-1}{
  \begin{scope}[xscale=\sign]
   \fill[black!5] \halfarc -- (-.002,0) -- cycle;
   \draw \halfarc;
  \end{scope}
 }
 \draw (-0.409599,0)--(0.409599,0);
 \fill (0,0) circle[radius=1.55pt];
 \node at (0,-.17) {Maximizer $\Omega_*$};
 \node at (0,-.34) {$J\approx0.358127$};
 \end{scope}
\end{tikzpicture}
\caption{Three domains of area one drawn to scale. Each dot is a point
of maximum gradient.}
\label{shapes}
\end{figure}

Figure~\ref{shapes} compares $\Omega_*$ with the disk and the best
ellipse. For an ellipse of semiaxis ratio $r\ge1$ one has
$J(D)=r^{3/2}/(\sqrt\pi(1+r^2))$, which is largest at $r=\sqrt3$
\cite{HS}. Evaluating \eqref{map} numerically as in
Section~\ref{odd} gives $C_*\approx0.358127211$, about
$1.2\times10^{-6}$ above the value found by Hoskins and Steinerberger.

\subsection{Boundary regularity and stability}
Huang \cite[Theorem~1.2]{Huang} proved that if a maximizer has
$C^{2+\varepsilon}$ boundary, points of zero curvature accumulate at
a point of maximum gradient. In arbitrary dimension, van den Berg,
Bucur and Nahon \cite[Theorems~3 and 4]{BBN} gave a lower bound on
the size of the flat portion centered at each such point and proved
the existence of an axially symmetric maximizer.

The formula for $F$ also answers the smoothness question. The only
loss of regularity occurs at the two ends of the segment. At
horizontal distance $s$ from either endpoint, the height
of the arc above the supporting line is asymptotic to a positive
multiple of $s^{3/2}$. In particular $\partial\Omega$ is $C^{1,1/2}$
and the exponent $1/2$ is optimal (Proposition~\ref{geometry}).

Our second result gives a quantitative form of uniqueness. We write
$D\mathbin{\triangle} E$ for the symmetric difference of $D$ and $E$.

\begin{theorem}\label{stability}
If $D$ is a convex planar domain of area one, then for some rigid motion $T$,
\begin{equation}\label{deficit}
 \left(\frac{G(D)}{C_*}\right)^2+
 \frac14|D\mathbin{\triangle} T\Omega_*|^2\le 1.
\end{equation}
\end{theorem}

In particular, if $G(D)\ge(1-\varepsilon)C_*$ with
$0\le\varepsilon\le1$, then
$|D\mathbin{\triangle} T\Omega_*|\le\sqrt{8\varepsilon}$.

\subsection{Outline of the proof}
We fix the point where we measure the normal derivative and take it to
be the origin. The proof uses two parametrizations of the boundary.

To find $\Omega$ we use conformal maps, as in Huang \cite{Huang}.
With the normalization $F(\infty)=0$, the area and the normal
derivative at zero have simple expressions in terms of the height
$Y=\operatorname{Im}F|_{\R}$. Differentiating the Euler--Lagrange
equation for $Y$ leads to the eigenvalue problem for $\phi$.

It is difficult to tell which variations of $Y$ preserve convexity.
To prove optimality we describe the boundary by its radius about zero
and allow nonconvex competitors. The key observation is that the
normal derivative at zero is concave in the radius. Its first
variation at $\Omega$ therefore gives a bound for all competitors.

We reduce both theorems to this bound in Section~\ref{reduction}
and prove concavity in Section~\ref{concavity}. Section~\ref{construction}
gives the construction of $\Omega$ and its torsion function.
We compute the first variation in Section~\ref{proof}.

\section{Reduction to a boundary estimate}\label{reduction}
Let $D$ be a bounded open subset of $\HH$ which agrees with $\HH$
near zero. We use the same weak definition of $u_D$ and write
\[
 Q(D)=\partial_y u_D(0)=\lim_{y\downarrow0}\frac{u_D(iy)}y.
\]
Indeed, $u_D(x+iy)+y^2/2$ is harmonic in a half-disk about zero with
zero trace on the diameter, so it extends harmonically by odd reflection.

For a positive continuous function $R$ on $[0,\pi]$, put
\[
 D_R=\{re^{i\theta}:0<\theta<\pi,\ 0<r<R(\theta)\},\qquad
 \Q(R)=Q(D_R).
\]
Here $D_R$ agrees with $\HH$ near zero since $R$ has a positive minimum.
We do not assume $D_R$ is convex. We use the inner product and norm
of $L^2(0,\pi)$, so that $|D_R|=\norm R_2^2/2$.

\begin{proposition}\label{radialbound}
The domain $\Omega_*$ has the form $D_{R_*}$ with $R_*$ positive and
continuous on $[0,\pi]$. For every positive $R\in C[0,\pi]$,
\begin{equation}\label{support}
 \Q(R)\le\frac{C_*}2\int_0^\pi R_*R\,\rd\theta,
\end{equation}
with equality for $R=R_*$.
\end{proposition}

We defer the proof of Proposition~\ref{radialbound} to
Section~\ref{proof}. For $|D_R|=1$, Cauchy--Schwarz immediately gives
$\Q(R)\le C_*$. A general convex domain need not have a straight side
through a point of maximum gradient. To apply \eqref{support} there
we enlarge the domain slightly, keeping its supporting line fixed.

\begin{proof}[Proof of Theorem~\ref{stability}]
Let $|D|=1$. By van den Berg, Bucur and Nahon
\cite[Theorem~1]{BBN}, $u_D$ is differentiable relative to $\overline D$
at every boundary point and $|\nabla u_D(p)|=G(D)$ for some
$p\in\partial D$. Since $-\Delta u_D=1$, we have $G(D)>0$.
The gradient vanishes at angular points, so $p$ has a unique supporting
line. The boundary values of $u_D$ and its positivity in $D$ imply
that $\nabla u_D(p)$ points along the inward normal.

Translate $p$ to zero and rotate the inward unit normal to $i$. Then
$D\subset\HH$. Locally the boundary is a convex graph with horizontal
tangent at zero, so $iy\in D$ for all sufficiently small $y>0$. Hence
\begin{equation}\label{max}
 G(D)=\lim_{y\downarrow0}\frac{u_D(iy)}y.
\end{equation}
For $\delta>0$ put $B_\delta=B_\delta(0)$ and
$D_\delta=(D+B_\delta)\cap\HH$. Since $0\in\overline D$, the convex
set $D+B_\delta$ contains $B_\delta$. Its gauge
$m(x)=\inf\{s>0:x\in s(D+B_\delta)\}$ is subadditive and satisfies
$m(x)\le |x|/\delta$, so it is Lipschitz. It is positive on the unit
circle by boundedness. Thus $D_\delta=D_{R_\delta}$ with
$R_\delta(\theta)=1/m(e^{i\theta})$ positive and continuous.
By comparison $u_D\le u_{D_\delta}$ in $D$, so \eqref{max} and
\eqref{support} give
\begin{equation}\label{enlarge}
 G(D)\le\Q(R_\delta)\le\frac{C_*}2\langle R_*,R_\delta\rangle.
\end{equation}

Let $R$ be the pointwise limit of $R_\delta$ as $\delta\downarrow0$.
The sets $D_\delta$ decrease to $\overline D\cap\HH$, which differs
from $D$ by a null set. By polar integration and dominated convergence,
\[
 \norm R_2^2=2,\qquad
 |D\mathbin{\triangle}\Omega_*|=\frac12\int_0^\pi|R^2-R_*^2|\,\rd\theta.
\]
Put $c=\langle R,R_*\rangle/2$. Passing to the limit in
\eqref{enlarge} gives $G(D)/C_*\le c$. Since
$\norm{R\pm R_*}_2^2=4(1\pm c)$, we also have
\[
 |D\mathbin{\triangle}\Omega_*|
 \le\frac12\norm{R-R_*}_2\norm{R+R_*}_2
 =2\sqrt{1-c^2}.
\]
Combining these inequalities and undoing the rigid motion gives
\eqref{deficit}.
\end{proof}

\begin{proof}[Proof of Theorem~\ref{main}]
Proposition~\ref{geometry} and Lemma~\ref{identity} below establish
the geometric properties of $\Omega$ and give its area.
By Theorem~\ref{stability} and scaling, \eqref{sharp} holds with $C=C_*$.
Equality in \eqref{support} at $R_*$ gives
\[
 C_*=\Q(R_*)\le G(\Omega_*)\le C_*,
\]
so the constant is sharp.

Every domain similar to $\Omega_*$ therefore attains equality.
Conversely, suppose $D$ attains equality and scale it to have area one.
The proof of Theorem~\ref{stability} gives
$|D\mathbin{\triangle}\Omega_*|=0$ in the coordinates chosen at $p$.
Two open sets agreeing almost everywhere have the same closure, and
an open convex set is the interior of its closure. Thus $D=\Omega_*$
in these coordinates.

The rigid motion takes $p$ to zero, the midpoint of the only straight
side of $\Omega_*$. Since the choice of $p$ was arbitrary, every
maximizing boundary point of $D$ must be the midpoint of its unique
straight side.
No interior point maximizes the gradient since
$\Delta|\nabla u_D|^2=2\sum_{i,j}(\partial_{ij}u_D)^2\ge1$.
\end{proof}

\section{Concavity under radial interpolation}\label{concavity}
The estimate \eqref{support} says that $\Q$ lies below a linear
functional which agrees with it at $R_*$. We obtain this functional
by taking a tangent to $\Q$ at the maximizing radius.

\begin{proposition}\label{concave}
For positive $R,S\in C[0,\pi]$ and $0\le t\le1$,
\[
 \Q((1-t)R+tS)\ge (1-t)\Q(R)+t\Q(S).
\]
\end{proposition}

\subsection{Comparison of torsion functions}
For two radial domains the radii of their intersection and union
are the pointwise minimum and maximum of their radii. This leads
us to consider the inequality
\begin{equation}\label{lattice}
 Q(D)+Q(E)\le Q(D\cap E)+Q(D\cup E).
\end{equation}
Together with $Q(sD)=sQ(D)$, this will imply
Proposition~\ref{concave}.

\begin{lemma}\label{comparison}
Let $D,E$ be bounded open subsets of $\HH$ which agree with $\HH$ near
zero. Then \eqref{lattice} holds.
Also $Q(sD)=sQ(D)$ for $s>0$, and $Q(D)\le Q(E)$ if $D\subset E$.
If $D_n\uparrow D$ with each $D_n$ in this class, then $Q(D_n)\to Q(D)$.
\end{lemma}

\begin{proof}
The scaling assertion follows from $u_{sD}(sx)=s^2u_D(x)$.
Throughout the proof we extend the torsion functions by zero.

We recall the weak comparison argument since the domains need not have
smooth boundary. If $v\in H^1(\R^2)$ and $0\le v\le\min(w_D,w_E)$ for
nonnegative $w_D\in H^1_0(D)$ and $w_E\in H^1_0(E)$, then
$v\in H^1_0(D\cap E)$. Indeed, approximate $w_D,w_E$ in $H^1$ by smooth
functions compactly supported in the corresponding sets. The minimum of
$v$ and the positive parts of both approximants converges to $v$ in
$H^1$ and has compact support in $D\cap E$. Mollification gives the claim.

If $D\subset E$, then $(u_D-u_E)_+\le u_D\in H^1_0(D)\subset H^1_0(E)$,
so we can test both equations against $(u_D-u_E)_+$.
Subtracting gives $\int|\nabla (u_D-u_E)_+|^2=0$, so $u_D\le u_E$.
Now put
\[
 v=(u_D+u_E-u_{D\cup E}-u_{D\cap E})_+.
\]
Comparison with $u_{D\cup E}$ gives $v\le\min(u_D,u_E)$. Testing all
four equations against $v$ and adding with the indicated signs gives
$\int |\nabla v|^2=0$. Thus $u_D+u_E\le u_{D\cap E}+u_{D\cup E}$.
Evaluating the two comparisons at $iy$, dividing by $y$ and letting
$y\downarrow0$ gives monotonicity and \eqref{lattice}.

Finally, $u_{D_n}$ is the orthogonal projection of $u_D$ onto $H^1_0(D_n)$
in the gradient inner product. The union of these spaces contains
$C_c^\infty(D)$, so $u_{D_n}\to u_D$ in $H^1_0(D)$. The differences
are harmonic in a fixed half-disk and vanish on the diameter. By odd
reflection and the interior gradient estimate,
\begin{equation}\label{local}
 |\partial_y h(0)|\le C_\rho\norm h_{L^2(B_\rho\cap\HH)}
\end{equation}
for any such harmonic function $h$ on $B_\rho\cap\HH$, with
$B_\rho=B_\rho(0)$. Applying this to the differences proves convergence
of the derivatives.
\end{proof}

\subsection{Proof of concavity}
For a step function the radius is specified by finitely many
numbers. For $x,y\in(0,\infty)^m$ let
$x\wedge y$ and $x\vee y$ denote their coordinatewise minimum and maximum.

\begin{lemma}\label{orthant}
Let $P:(0,\infty)^m\to\R$ be continuous and homogeneous of degree one.
If
\[
 P(x)+P(y)\le P(x\wedge y)+P(x\vee y)
\]
for all $x,y$, then $P$ is concave.
\end{lemma}

\begin{proof}
Suppose first that $P$ is smooth and let $A=D^2P(x)$. Applying the
inequality to $x+he_i$ and $x+he_j$ gives $A_{ij}\ge0$ for $i\ne j$.
Differentiating $x\cdot\nabla P(x)=P(x)$ gives $Ax=0$. Hence
\[
 v^TAv=-\sum_{i<j}A_{ij}x_ix_j
       \left(\frac{v_i}{x_i}-\frac{v_j}{x_j}\right)^2\le0.
\]
For continuous $P$, convolve in logarithmic coordinates. That is, take a
smooth nonnegative compactly supported approximate identity $\rho_\varepsilon$
on $\R^m$ and put
\[
 P_\varepsilon(x)=\int_{\R^m} P(e^{s_1}x_1,\ldots,e^{s_m}x_m)
                        \rho_\varepsilon(s)\,\rd s.
\]
Positive diagonal maps commute with minimum, maximum and scalar
multiplication. Thus $P_\varepsilon$ satisfies the same hypotheses and
is smooth. Letting $\varepsilon\downarrow0$ proves the lemma.
\end{proof}

\begin{proof}[Proof of Proposition~\ref{concave}]
Partition $[0,\pi]$ into $m$ closed intervals with disjoint interiors.
For $x\in(0,\infty)^m$, let $D[x]$ have radius $x_j$ in the interior
of the $j$th interval. On each common ray take the smaller of the two
adjacent radii, so the set is open. Then
\[
 D[x\wedge y]=D[x]\cap D[y],\qquad D[x\vee y]\supset D[x]\cup D[y].
\]
The inclusion can be strict on the common rays. By Lemma~\ref{comparison},
$P(x)=Q(D[x])$ satisfies the lattice inequality of Lemma~\ref{orthant}
and is homogeneous of degree one. It is continuous since
\[
 \min_j\frac{y_j}{x_j}\,P(x)\le P(y)\le\max_j\frac{y_j}{x_j}\,P(x).
\]
It follows that $P$ is concave.

Sample $R$ and $S$ at the same point of each interval and let the mesh
tend to zero. The step radii obtained from either function or their
convex combination converge uniformly to the corresponding continuous
radius, including on the common rays. Since the limiting radius is
bounded below by a positive constant, the step domains lie between
two dilates of the limiting domain with factors tending to one.
Monotonicity and homogeneity now give the result.
\end{proof}

\subsection{A sufficient condition for optimality}
We will compute the first variation only along the open arc of the
candidate domain. The following lemma shows that we need no information
about variations at the two ends of the straight side.

\begin{lemma}\label{tangent}
Let $R_0\in C[0,\pi]$ be positive. Suppose that for some $\kappa>0$,
\begin{equation}\label{stationary}
 \Q(R_0)=\kappa\norm{R_0}_2^2,\qquad
 \left.\frac{\rd}{\rd t}\Q(R_0+tf)\right|_{t=0}
       =\kappa\int_0^\pi R_0 f\,\rd\theta
       \quad (f\in C_c^\infty(0,\pi)).
\end{equation}
Then for every positive $R\in C[0,\pi]$,
\begin{equation}\label{tangent-est}
 \Q(R)\le\kappa\int_0^\pi R_0 R\,\rd\theta.
\end{equation}
\end{lemma}

\begin{proof}
If $R-R_0=f\in C_c^\infty(0,\pi)$, concavity gives
\[
 \Q(R)-\Q(R_0)\le\left.\frac{\rd}{\rd t}\Q(R_0+tf)\right|_{t=0}.
\]
This proves \eqref{tangent-est} by \eqref{stationary}. By uniform
approximation it also holds when $f$ is continuous and vanishes near
both endpoints, since $\Q$ is continuous under uniform convergence
to a positive radius.

Both sides of \eqref{tangent-est} are homogeneous of degree one
in $R$. Since $R$ has a positive minimum, we may therefore dilate
$D_R$ so that $R\ge R_0$. Choose continuous cutoffs
$0\le\chi_n\le1$ supported in $(0,\pi)$ with $\chi_n\uparrow1$
there. Then $R_n=R_0+\chi_n(R-R_0)$ agrees with $R_0$ near the
endpoints and $D_{R_n}\uparrow D_R$. Apply \eqref{tangent-est} to
$R_n$ and pass to the limit by Lemma~\ref{comparison} and monotone
convergence.
\end{proof}

\section{Construction of the maximizing domain}\label{construction}

\subsection{The equation for the height}
To see how \eqref{map} arises, consider a bounded convex domain
$D\subset\HH$ with a straight side containing zero in its relative
interior. Take a conformal map $F$ from $\HH$ onto $D$ with
$F(\infty)=0$, normalized so that $I$ parametrizes the rest of the
boundary. For this calculation assume the boundary values
$F(t)=X(t)+iY(t)$ are smooth. We regard $Y$ as unknown and use
$M,N$ for its integrals as in \eqref{moments}.

Since $Y=0$ off $I$, the Poisson formula for $\operatorname{Im}F$
and the normalization at infinity give the integral for $F$ in
\eqref{map}. Write $L$ for the restricted half-Laplacian on $I$.
The Cauchy--Riemann equations give $X'=\partial_y\operatorname{Im}F=-LY$
on $I$. Thus by Green's formula,
\[
 |D|=-\int_I YX'=\int_I YLY.
\]
To compute $Q(D)$, observe that $u_D(w)+(\operatorname{Im}w)^2/2$
is harmonic. Composing with $F$ gives the Poisson extension of
$Y^2/2$. As $y\to\infty$ the two Poisson integrals give
\[
 F(iy)=\frac{iM}{\pi y}+O(y^{-2}),\qquad
 u_D(F(iy))=\frac{N}{2\pi y}+O(y^{-2}).
\]
Dividing the second expression by $\operatorname{Im}F(iy)$ and
passing to the limit gives $Q(D)=N/(2M)$. We are led to maximize
\[
 \frac{Q(D)}{\sqrt{|D|}}
 =\frac{\int_I Y^2}{2\big(\int_I Y\big)\big(\int_I YLY\big)^{1/2}}.
\]
Formally varying $Y$ by a function in $C_c^\infty(I)$ and setting
the first variation of the logarithm equal to zero gives
\[
 LY=\frac{2|D|}{N}Y-\frac{|D|}{M}.
\]
Differentiation removes the constant. Since $Y$ vanishes at the
endpoints, differentiating its zero extension introduces no boundary
terms. Thus $-Y'$ should be an eigenfunction of $L$. For an even
height decreasing on $(0,1)$ we want an odd eigenfunction positive
on $(0,1)$, which singles out the second eigenfunction.

This calculation serves only to identify the candidate. We now take
$\phi,Y,F$ as in \eqref{moments} and \eqref{map}. Our first task is to
prove that $F$ is one-to-one and that its image is convex. The main
fact we will need for convexity is the concavity of $\phi$ on $(0,1)$.

\subsection{The first odd eigenfunction}\label{odd}
For $f$ on $\R$, write $\widehat f(\xi)=\int_\R e^{-ix\xi}f(x)\,\rd x$.
The operator $L$ on $I$ is associated with the form
\begin{equation}\label{energy}
 \E(f,g)=\frac1{2\pi}\int_\R |\xi|\,\widehat f(\xi)
             \overline{\widehat g(\xi)}\,\rd\xi,\qquad
 \mathcal V=\overline{C_c^\infty(I)}^{\,H^{1/2}(\R)}.
\end{equation}
The test functions are extended by zero. Thus $L$ acts by the
whole-line multiplier $|\xi|$ followed by restriction to $I$.
The compact embedding $\mathcal V\hookrightarrow L^2(I)$ gives a
discrete spectrum. We number the eigenvalues from $\lambda_1$, counting multiplicity,
so that $a=\lambda_2$ and $\E(\phi,g)=a\int_I\phi g$ for every real
$g\in\mathcal V$.

\begin{lemma}\label{profile}
The eigenvalue $a$ is simple. Its eigenfunction $\phi$ is odd and,
with the choice of sign in Section~1, positive and strictly concave on
$(0,1)$. Also $\phi'(0)>0$, $\phi\in C^\infty(I)\cap C^{1/2}(\R)$, and
\begin{equation}\label{endpoint}
 \lim_{t\uparrow1}\frac{\phi(t)}{\sqrt{1-t}}=c_0
 \quad\text{for some }c_0>0.
\end{equation}
\end{lemma}

\begin{proof}
Simplicity and parity follow from Kulczycki, Kwa\'snicki, Ma{\l}ecki and
Stos \cite[Theorem~6 and Corollary~3]{KKMS}. To see why the second
eigenfunction is concave on half the interval, let $\Psi(x)=g(|x|)$ be
the positive first eigenfunction of the restricted half-Laplacian on
the unit ball in $\R^3$. By Dyda, Kuznetsov and Kwa\'snicki
\cite[Proposition~1 and Theorem~2]{DKK}, its eigenvalue is $a$ and,
after scaling $\Psi$,
\[
 \phi(t)=t g(|t|),\qquad -1<t<1.
\]
In particular $\phi'(0)=g(0)>0$. Kassmann and Silvestre
\cite[Theorem~1.1 and its proof, Proposition~2.1]{KS} give interior
smoothness, $1/2$-H\"older continuity of the zero extension and
$-\Delta\Psi>0$ in the ball. Here their exponent is $\alpha=1$.
Consequently for $0<t<1$,
\[
 \phi''(t)=tg''(t)+2g'(t)=t\Delta\Psi(t,0,0)<0.
\]
Finally the right hand side $a\Psi$ is bounded and positive in the ball.
By the boundary regularity theorem of Ros-Oton and Serra
\cite[Theorem~1.2]{ROS} and the fractional Hopf lemma
\cite[Section~1]{ROS}, $\Psi(x)/(1-|x|)^{1/2}$ extends continuously
to the boundary with positive values. This gives \eqref{endpoint}.
\end{proof}

\emph{Numerical evaluation.}
We can approximate $C_*$ to arbitrary accuracy by the Rayleigh--Ritz
method (cf.\ \cite[Section~3]{DKK}). We use trial functions
$\sqrt{1-x^2}\,p(x)$ with $p$ odd of degree at most $2n-1$, taking
$n=64$ in Figure~\ref{shapes}. Their span is dense in the odd part
of $\mathcal V$ as $n\to\infty$. Indeed, for odd $f\in C_c^\infty(I)$,
approximating $f/\sqrt{1-x^2}$ in $C^1[-1,1]$ by odd polynomials gives
approximation of $f$ in $W^{1,3/2}_0(I)\subset\mathcal V$.
By simplicity the first Ritz pair converges, after normalization, to
$(a,\phi)$ in $\R\times L^2(I)$, which suffices in \eqref{map}.

\subsection{The boundary curve}
Use the conventions
\[
 Hf(t)=\frac1\pi\pv\int_\R\frac{f(s)}{t-s}\,\rd s,\qquad
 \mathcal C f(z)=-\frac1\pi\int_\R\frac{f(s)}{z-s}\,\rd s,\quad z\in\HH.
\]
Then $H\partial_t$ has multiplier $|\xi|$ and, for compactly supported
real-valued H\"older functions,
\begin{equation}\label{trace}
 \mathcal C f(t+i0)=-Hf(t)+if(t).
\end{equation}
Indeed, the imaginary part is the Poisson extension of $f$. In the
real part one can subtract $f(t)$ in a symmetric neighborhood of $t$.
For $f\in C^\alpha$, $0<\alpha<1$, the remaining integrand there is
bounded by a constant times $|t-s|^{\alpha-1}$, which also gives
continuity up to the real line.

Write $\gamma(t)=F(t+i0)=X(t)+iY(t)$. Since $Y'=-\phi$ on $\R$,
$Y\in C^{1,1/2}(\R)$ and $Y|_I\in H^1_0(I)\subset\mathcal V$.
Integration by parts gives $F'=-\mathcal C\phi$, which is continuous
up to the boundary. We claim that for some $b$,
\begin{equation}\label{velocity}
 \gamma'(t)=v(t)-i\phi(t),\qquad v(t)=b-aY(t),\qquad -1\le t\le1.
\end{equation}
In fact $X'=H\phi$ by \eqref{trace}, and $(H\phi)'=a\phi=-aY'$
in distributions on $I$ by \eqref{energy}. Integrating and using
continuity gives \eqref{velocity}, including at the endpoints. By
oddness and Lemma~\ref{profile},
\begin{equation}\label{signs}
 b=H\phi(1)=\frac2\pi\int_0^1\frac{s\phi(s)}{1-s^2}\,\rd s>0,\qquad
 v(0)=H\phi(0)=-\frac2\pi\int_0^1\frac{\phi(s)}s\,\rd s<0.
\end{equation}
The function $F'-iaF-b$ has purely imaginary boundary values on $I$.
Schwarz reflection extends it through $I$. Integrating the resulting
equation for $(e^{-iaz}F)'$ extends $F$ holomorphically through $I$ as
well.

\begin{proposition}\label{geometry}
The map $F$ takes $\HH$ conformally and bijectively onto a bounded
convex domain $\Omega\subset\HH$. Its boundary consists of the segment
$[-\ell,\ell]$, where $\ell=-F(1)>0$, and the arc $\Gamma=\gamma(I)$.
The arc is real analytic with strictly positive curvature. The boundary
is $C^{1,1/2}$ and fails to be $C^{1,\alpha}$ for $\alpha>1/2$ at
both endpoints of the segment.
\end{proposition}

\begin{proof}
The integral in \eqref{map} gives
\[
 \ell=\frac1\pi\int_I\frac{Y(s)}{1-s}\,\rd s>0,\qquad
 F'(t)=\frac1\pi\int_I\frac{Y(s)}{(t-s)^2}\,\rd s>0\quad (|t|>1).
\]
Since $Y$ is even, $X$ is odd. Thus the two exterior intervals trace
the segment from $-\ell$ to $\ell$, meeting at $F(\infty)=0$. For
$0<t<1$, $Y$ is strictly decreasing and $X''=a\phi>0$. Since
$X(0)=0$ and $X(1)=-\ell$, we have $X(t)\le-\ell t$. This half of
the arc lies to the left of the imaginary axis and the other half is
its reflection. It follows that $F$ maps $\R\cup\{\infty\}$ one-to-one
onto a Jordan curve.

After mapping the disk onto $\HH$, apply the argument principle on
circles tending to the unit circle. For a point off the curve the
number of preimages, counted with multiplicity, equals the winding
number. This is zero outside and has absolute value one inside.
The open mapping theorem rules out a preimage of a boundary point.
Thus $F$ is one-to-one onto the bounded component and extends to a
homeomorphism of the compactified closed half-plane onto $\overline\Omega$.
By \eqref{map}, $\operatorname{Im}F>0$ in $\HH$.

By \eqref{velocity} and \eqref{signs}, $\gamma'$ never vanishes. To
check convexity it remains to determine the sign of
\begin{equation}\label{turn}
 \det(\gamma',\gamma'')=a\phi^2-v\phi'.
\end{equation}
This is even and is positive at zero. On $(0,1)$, $v'=a\phi>0$, so
$v$ has a unique zero $t_0$ there. Fix $t\in(0,1)$. We need only consider
$v(t)\phi'(t)>0$. In this case the tangent line to $\phi$ at $t$
decreases as we move from $t$ toward $t_0$. With $d=|t-t_0|$, concavity
gives
\[
 0<\phi(t_0)\le\phi(t)-d|\phi'(t)|,\qquad
 |v(t)|=a\left|\int_{t_0}^t\phi(s)\,\rd s\right|\le ad\phi(t).
\]
Thus $|v(t)\phi'(t)|\le a\phi(t)d|\phi'(t)|<a\phi(t)^2$.

By \eqref{turn} and the sign of $-\phi$, the tangent angle increases from $0$ to $\pi$ to $2\pi$ as
$t$ goes from $-1$ to $0$ to $1$, and is constant on the segment.
Every tangent line supports the region. Indeed, starting at the point
of tangency, the signed height above that line first increases and then
decreases back to zero, by the sign of the sine of the relative angle.
This proves convexity.

At $t=1$, $X'(1)=b>0$. Near this endpoint the arc is a graph with
derivative $-\phi(t)/v(t)$, which is $1/2$-H\"older and tends to zero.
The graph joins the segment with the same regularity. More precisely,
by \eqref{endpoint},
\[
 X(1)-X(t)\sim b(1-t),\qquad
 Y(t)\sim \frac{2c_0}3(1-t)^{3/2}\qquad(t\uparrow1).
\]
This rules out every larger H\"older exponent for the tangent. Reflection
gives the same result at the other endpoint.
\end{proof}

The domain $\Omega$ agrees with $\HH$ near zero since $\gamma([-1,1])$ is
compact and avoids zero. Write $\nu$ for the outward unit normal. At
each $w\in\Gamma$ we have $w\cdot\nu(w)>0$. Otherwise the supporting
line at $w$ would pass through zero, hence contain the segment, which
is impossible since $\operatorname{Im}w>0$. It follows that
\[
 \frac{\rd}{\rd t}\arg\gamma(t)
 =\frac{|\gamma'(t)|\,\gamma(t)\cdot\nu(\gamma(t))}{|\gamma(t)|^2}>0
 \qquad(t\in I).
\]
The argument increases from $0$ to $\pi$. We may therefore write
$\Omega=D_{R_0}$, where $R_0(\arg\gamma(t))=|\gamma(t)|$ is positive
and continuous on $[0,\pi]$ and smooth on $(0,\pi)$.

\subsection{The torsion function}
The harmonic function $u_\Omega(w)+(\operatorname{Im}w)^2/2$ has
boundary values $Y^2/2$ in the conformal coordinate. Put
$A=\mathcal C(Y^2/2)$. To find the gradient we need the quotient
$A'/F'$, which we can compute using \eqref{velocity}.

\begin{lemma}\label{identity}
For $z\in\HH$,
\begin{equation}\label{quadratic}
 A'(z)=\frac ba F'(z)-\frac{F'(z)^2}{2a}.
\end{equation}
In particular, $aN=2bM$ and $|\Omega|=bM=aN/2$.
\end{lemma}

\begin{proof}
Since $A'=-\mathcal C(Y\phi)$, its imaginary part on $I$ is $-Y\phi$.
By \eqref{velocity}, the imaginary part of the right hand side of
\eqref{quadratic} there is
\[
 -\frac ba\phi+\frac va\phi=-Y\phi.
\]
Both imaginary parts vanish off $I$. The difference is bounded and
holomorphic with continuous real boundary values and tends to zero
at infinity. Reflection and Liouville's theorem give \eqref{quadratic}.
As $z\to\infty$,
\begin{equation}\label{infinity}
 F(z)=-\frac M{\pi z}+O(|z|^{-3}),\qquad
 F'(z)=\frac M{\pi z^2}+O(|z|^{-4}),\qquad
 A'(z)=\frac N{2\pi z^2}+O(|z|^{-4}).
\end{equation}
Comparing coefficients of $z^{-2}$ gives $aN=2bM$. By Green's formula,
\[
 |\Omega|=-\int_I Y(t)X'(t)\,\rd t=aN-bM=bM.\qedhere
\]
\end{proof}

\begin{proposition}\label{flux}
We have
\begin{equation}\label{boundary}
 Q(\Omega)=\frac ba=\frac N{2M},\qquad
 -\partial_\nu u_\Omega(\gamma(t))=\frac{|\gamma'(t)|}{2a}
 \quad(t\in I).
\end{equation}
\end{proposition}

\begin{proof}
For $w\in\Omega$ put $B(w)=A(F^{-1}(w))$ and
\[
 U(w)=\operatorname{Im}B(w)-\frac12(\operatorname{Im}w)^2.
\]
Then $-\Delta U=1$, and \eqref{trace} gives continuous zero boundary
values. Viewing the gradient as a complex number, we obtain from
\eqref{quadratic}
\begin{equation}\label{gradient}
 \nabla U(F(z))=i\left(\overline{B'(F(z))}-\operatorname{Im}F(z)\right)
   =i\left(\frac ba-\frac{\overline{F'(z)}}{2a}
                        -\operatorname{Im}F(z)\right).
\end{equation}
The gradient is bounded, so $U\in H^1(\Omega)$ and the trace theorem
gives $U\in H^1_0(\Omega)$. Consequently $U=u_\Omega$.

The right hand side extends continuously to the boundary, including
$F(\infty)=0$, where \eqref{infinity} gives $\nabla U(0)=ib/a$.
On the arc, \eqref{velocity} gives
\[
 \nabla U(\gamma(t))=\frac{i}{2a}\big(2v(t)-\overline{\gamma'(t)}\big)
                    =\frac{i\gamma'(t)}{2a}.
\]
The inward unit normal is $i\gamma'(t)/|\gamma'(t)|$, proving
\eqref{boundary}.
\end{proof}

The midpoint value gives the first identity in \eqref{stationary}.
Indeed, setting $\kappa=1/(2aM)$, we have
\begin{equation}\label{first}
 \Q(R_0)=\frac ba=2\kappa|\Omega|=\kappa\norm{R_0}_2^2,\qquad
 \frac{Q(\Omega)}{\sqrt{|\Omega|}}=2\kappa\sqrt{|\Omega|}=C_*.
\end{equation}

\section{First variation of the normal derivative}\label{proof}
It remains to prove Proposition~\ref{radialbound}. By
Lemma~\ref{tangent} and \eqref{first}, it suffices to compute the
derivative of $\Q$ at $R_0$ in directions supported away from the
endpoints of $(0,\pi)$.

\subsection{The normal derivative of a harmonic extension}
Suppose that the arc $\Gamma$ moves with velocity $V$ while the
segment stays fixed. Formally, differentiating the torsion equation
at a fixed interior point gives a harmonic function. Differentiating
the zero boundary condition along the moving arc gives its boundary
values
\[
 -V\cdot\nabla u_\Omega=q(V\cdot\nu),\qquad q=-\partial_\nu u_\Omega.
\]
Before justifying this calculation, we determine how boundary data
on the arc contribute to the normal derivative at zero.

Let $g\in C_c^\infty(I)$ be real valued. The harmonic function $h$ in
$\Omega$ with $h(\gamma(t))=g(t)$ and $h=0$ on the segment is given by
\[
 h(F(z))=\operatorname{Im}\mathcal C g(z).
\]
The Dirichlet integral of $h\circ F$ is $\E(g,g)$ by Plancherel's
theorem. Conformal invariance and boundedness of $h$ therefore give
$h\in H^1(\Omega)$.

Since $F(\infty)=0$, use the coordinate $\zeta=-1/z$. By
\eqref{infinity} and the definition of $\mathcal C$,
\[
 F(-1/\zeta)=\frac M\pi\zeta+O(|\zeta|^3),\qquad
 \mathcal C g(-1/\zeta)=\frac\zeta\pi\int_I g(t)\,\rd t+O(|\zeta|^2).
\]
Inverting the first expansion and substituting into the second gives
\begin{equation}\label{observation}
 \partial_y h(0)=\frac1M\int_I g(t)\,\rd t
     =\int_\Gamma g(\gamma^{-1}(w))\,k(w)\,\rd\sigma(w),\qquad
 k(\gamma(t))=\frac1{M|\gamma'(t)|}.
\end{equation}
The factor $|\gamma'(t)|$ in \eqref{boundary} cancels the one arising
from the change to arclength. Hence
\begin{equation}\label{product}
 q(\gamma(t))k(\gamma(t))
 =\frac{|\gamma'(t)|}{2a}\,\frac1{M|\gamma'(t)|}
 =\kappa\qquad(t\in I).
\end{equation}

\subsection{Variation of the domain}
We now justify the differentiation and show that \eqref{product}
makes the first variation of $Q$ proportional to that of area.
\begin{lemma}\label{variation}
For $V\in C_c^\infty(\HH;\R^2)$ and $\Omega_s=(\mathrm{id}+sV)(\Omega)$,
\begin{equation}\label{hadamard}
 \left.\frac{\rd}{\rd s}Q(\Omega_s)\right|_{s=0}
   =\int_\Gamma qk(V\cdot\nu)\,\rd\sigma
   =\kappa\left.\frac{\rd}{\rd s}|\Omega_s|\right|_{s=0}.
\end{equation}
\end{lemma}

\begin{proof}
Write $T_s=\mathrm{id}+sV$, $u=u_\Omega$ and $u_s=u_{\Omega_s}$.
We first differentiate $p_s=u_s\circ T_s$ on the fixed domain
$\Omega$. For small $|s|$, $T_s$ is a diffeomorphism and a change
of variables gives
\[
 \int_\Omega A_s\nabla p_s\cdot\nabla\psi
 =\int_\Omega J_s\psi,\qquad
 J_s=\det DT_s,\qquad A_s=J_s(DT_s)^{-1}(DT_s)^{-T}
\]
for every $\psi\in H^1_0(\Omega)$. The coefficients are differentiable
in $L^\infty$ and the forms are uniformly coercive. Hence the
associated operators $H^1_0(\Omega)\to H^{-1}(\Omega)$ and their
inverses depend differentiably on $s$. In particular
$p_s=u+s\dot p+o(s)$ in $H^1_0(\Omega)$.

To differentiate at a fixed interior point we subtract the change
due to the motion of the point. Put $h=\dot p-V\cdot\nabla u$. On
each compact subset of $\Omega$,
\[
 \frac{u_s-u}{s}=\frac{p_s-u}{s}\circ T_s^{-1}
                 +\frac{u\circ T_s^{-1}-u}{s}
     \longrightarrow h\quad\text{in }L^2.
\]
Here the Jacobians are uniformly bounded and composition with $T_s^{-1}$
converges strongly to the identity on $L^2$ by smooth approximation.
On each relatively compact subdomain the difference quotients are
harmonic for small $|s|$. Thus $h$ is harmonic, and the convergence
is locally uniform by the mean value property.

The support of $V$ stays away from the segment and its endpoints.
Since $F$ extends holomorphically across $I$ with nonzero derivative,
\eqref{gradient} shows that $u$ is smooth up to the open arc. Thus
$h\in H^1(\Omega)$. As $\dot p$ has zero trace, $h$ has trace
$q(V\cdot\nu)$ on $\Gamma$ and zero on the segment. By uniqueness
for the weak Dirichlet problem, \eqref{observation} applies with
$g(t)=(qV\cdot\nu)(\gamma(t))\in C_c^\infty(I)$.

It remains to pass to the normal derivative at zero. In a fixed
half-disk about zero, $T_s$ is the identity. There $(u_s-u)/s$ converges to $h$ in $H^1$ and vanishes
on the diameter. Applying \eqref{local} to the difference gives
convergence of the inward derivatives at zero. This proves the first
equality in \eqref{hadamard}. For the second use \eqref{product} and
the divergence theorem to obtain
\[
 \int_\Gamma qk(V\cdot\nu)\,\rd\sigma
 =\kappa\int_\Omega \operatorname{div} V
 =\kappa\left.\frac{\rd}{\rd s}|\Omega_s|\right|_{s=0}.\qedhere
\]
\end{proof}

\begin{proof}[Proof of Proposition~\ref{radialbound}]
Recall that $\Omega=D_{R_0}$. To vary the
radius by $sf$, where $f\in C_c^\infty(0,\pi)$, take
$\eta\in C_c^\infty(1/2,3/2)$ equal to one near $1$ and put
\[
 V(re^{i\theta})=\eta\left(\frac r{R_0(\theta)}\right)f(\theta)e^{i\theta}.
\]
Since $R_0$ is smooth on $(0,\pi)$, this defines a smooth vector
field compactly supported in $\HH$. For small $|s|$ the map
$\mathrm{id}+sV$ is increasing along each ray and takes $\Omega$
onto $D_{R_0+sf}$. By Lemma~\ref{variation},
\[
 \left.\frac{\rd}{\rd s}\Q(R_0+sf)\right|_{s=0}
 =\left.\frac\kappa2\frac{\rd}{\rd s}\norm{R_0+sf}_2^2\right|_{s=0}
 =\kappa\int_0^\pi R_0 f\,\rd\theta.
\]
Together with \eqref{first} this proves \eqref{stationary}. Hence
Lemma~\ref{tangent} gives
\[
 \Q(R)\le\kappa\int_0^\pi R_0R\,\rd\theta
        =\frac{C_*}2\int_0^\pi R_*R\,\rd\theta,
 \qquad R_*=\frac{R_0}{\sqrt{|\Omega|}},
\]
where we used $2\kappa\sqrt{|\Omega|}=C_*$. Equality holds for
$R=R_0$ by \eqref{first} and hence for $R=R_*$ by homogeneity.
\end{proof}

\section*{Formalization and acknowledgment}
The sharp inequality, the construction and the equality cases were
formalized in Lean.
The proof is available at
\href{https://github.com/fivestarfoxy/planar-torsion-gradient/tree/35f57fbe8cd7b5b5906fb81b0ad89d3aa5a0a01b}{\texttt{fivestarfoxy/planar-torsion-gradient}}
(revision \texttt{35f57fbe}, theorem \texttt{TorsionSubmission.paperTheorems}).
The stability estimate \eqref{deficit} and the optimal H\"older
exponent at the endpoints are proved here separately.

OpenAI's ChatGPT and Codex were used in developing the proofs, preparing
the manuscript, checking the calculations and formalizing the results.

\end{document}